\documentclass[EJP,preprint]{ejpecp} 

\SHORTTITLE{A Sharp Entropy Inequality for the Potts Channel}

\TITLE{A Sharp Entropy Inequality for the Potts Channel:
KL Contraction for Lazy Random Walks on Complete Bipartite Graphs} 

\AUTHORS{%
  Oleksandr~Volkov\footnote{University of California, Berkeley, United States of America.
    \BEMAIL{oleksandr_volkov@berkeley.edu}}\orcid{0009-0004-0247-9921}}
  

\AMSSUBJ{60J10; 94A17} 

\SUBMITTED{January 2, 2013} 
\ACCEPTED{December 13, 2014} 

\VOLUME{0}
\YEAR{2023}
\PAPERNUM{0}
\DOI{10.1214/YY-TN}

\ABSTRACT{
We study the nonlinear KL contraction profile of the Potts channel,
\[
  \mathcal F_{n,t}(c)
  :=
  \max\left\{
    D\bigl(tp+(1-t)U_n\Vert U_n\bigr):
    p\in\cP([n]),\ D(p\Vert U_n)=c
  \right\},
\]
where $U_n$ is the uniform distribution on $[n]$. For every
$n\geq3$, $t\in[0,1]$, and $c\in[0,\log n]$, we establish the sharp
global bound
\[
  \mathcal F_{n,t}(c)
  \leq
  \frac{\log n}{\log(2n)}
  \left[
    d_{\KL}\!\left(t\middle\Vert\frac12\right)+tc
  \right],
\]
where $d_{\KL}$ denotes binary relative entropy. We determine all equality cases and prove that the constant in this
bound is optimal. Equivalently,
we obtain a sharp entropy inequality for mixtures of an arbitrary
distribution with the uniform distribution.
As our main application, we compute the KL contraction coefficient
of the lazy random walk on $K_{n,n}$:
\[
  \eta_{\KL}(\pi,P)
  =
  \frac{\log n}{2\log(2n)},
  \qquad n\geq3,
\]
and prove that its only maximizers are point masses. This resolves, in full generality, the conjecture posed by Caputo,
Chen, Gu, and Polyanskiy.
}

\newcommand{\cP}{\mathcal{P}}
\newcommand{\Unif}{\operatorname{Unif}}
\newcommand{\Ber}{\operatorname{Bernoulli}}
\newcommand{\KL}{\mathrm{KL}}
\newcommand{\ind}{\mathbf{1}}

\begin{document}


\section{Introduction}
\label{sec:introduction}

One of the fundamental questions in the study of finite Markov chains
is how to quantify the loss of information in a single step. If $P$ is
a Markov kernel with stationary distribution $\pi$, then the
data-processing inequality gives
\[
  D(\nu P\Vert\pi)\leq D(\nu\Vert\pi).
\]
The optimal constant in the corresponding linear bound is
\[
  \eta_{\KL}(\pi,P)
  :=
  \sup_{\nu\ne\pi}
  \frac{D(\nu P\Vert\pi)}{D(\nu\Vert\pi)}
\]
and is called the KL contraction coefficient. The inequality with this
optimal constant is a strong data-processing inequality for relative
entropy.

The theory of strong data-processing inequalities goes back to the work
of Ahlswede and G\'acs~\cite{AhlswedeGacs1976}. Relative entropy
contraction for general Markov kernels was studied
in~\cite{DelMoralLedouxMiclo2003}, while a modern
information-theoretic approach was developed, among others,
in~\cite{Raginsky2016,PolyanskiyWu2017}. For finite Markov chains,
this theory is closely connected with logarithmic Sobolev
inequalities~\cite{DiaconisSaloffCoste1996} and their modified
versions~\cite{BobkovTetali2006}. Under nonnegative sectional
curvature, one-step Wasserstein contraction implies one-step relative
entropy contraction with the same constant
\cite[Theorem~1]{CaputoMunchSalez2025}.

Despite these general connections, computing the exact KL contraction
coefficient remains a nonlinear optimization problem over the
probability simplex. Even for highly symmetric kernels, the spectrum
alone determines neither the value of this coefficient nor its
maximizers. The determination of sharp entropy constants and the
classification of equality cases therefore constitute separate
problems. Sharp values of related entropy constants, together with a
classification of their extremizers for mean-field random walks and
block dynamics on permutations, were obtained
in~\cite[Theorems~1.1 and~1.9]{BristielCaputo2024}. A systematic
comparison of discrete- and continuous-time contraction coefficients,
along with several examples, is given in~\cite{CCGP2025}.

The central object of this paper is the nonlinear KL contraction
profile of the Potts channel. For $n\geq3$ and $t\in[0,1]$, let $Q_t$
denote the Potts channel, so that
\[
  pQ_t=tp+(1-t)U_n.
\]
Define
\[
  \mathcal F_{n,t}(c)
  :=
  \max\left\{
    D(pQ_t\Vert U_n):
    p\in\cP([n]),\ D(p\Vert U_n)=c
  \right\},
  \qquad 0\leq c\leq\log n.
\]
Thus, $\mathcal F_{n,t}(c)$ is the largest output relative entropy
among all input distributions with prescribed relative entropy $c$.
Our main analytic result establishes a sharp global upper bound for
this profile. Equivalently, for every $p\in\cP([n])$ and
$t\in[0,1]$,
\begin{equation}
  \frac{\log(2n)}{\log n}
  D\bigl(tp+(1-t)U_n\Vert U_n\bigr)
  \leq
  d_{\KL}\!\left(t\middle\Vert\frac12\right)
  +tD(p\Vert U_n).
  \label{eq:intro-entropy-inequality}
\end{equation}
Here and throughout, \(d_{\KL}\) denotes binary relative entropy.
The factor $\log(2n)/\log n$ is best possible. Moreover, equality in
\eqref{eq:intro-entropy-inequality} holds if and only if
\[
  (t,p)=\left(\frac12,U_n\right)
  \qquad\text{or}\qquad
  t=1
  \ \text{and $p$ is a point mass}.
\]

Inequality \eqref{eq:intro-entropy-inequality} has an equivalent
information-theoretic formulation. Suppose that $B\sim\Ber(t)$ and
\[
  \mathcal L(X\mid B=0)=U_n,
  \qquad
  \mathcal L(X\mid B=1)=p.
\]
Then \eqref{eq:intro-entropy-inequality} is equivalent to
\[
  H(B\mid X)
  \leq
  \frac{\log2}{\log n}H(X).
\]
Thus, the central inequality controls the residual uncertainty of the
mixture indicator in terms of the entropy of the mixture itself,
independently of the particular graph-theoretic application.

Our main application of \eqref{eq:intro-entropy-inequality} concerns
the lazy random walk on the complete bipartite graph $K_{n,n}$. The
two-block structure of this chain produces, after one step, precisely
the type of mixtures appearing above. Exploiting this structure, we
prove that
\begin{equation}
  \eta_{\KL}(\pi,P)
  =
  \frac{\log n}{2\log(2n)},
  \qquad n\geq3,
  \label{eq:intro-conjectured-value}
\end{equation}
and that, among all initial distributions different from $\pi$,
equality is attained only by point masses.

In~\cite[Example~4.4]{CCGP2025}, Caputo, Chen, Gu, and Polyanskiy
were led by numerical computations to predict
\eqref{eq:intro-conjectured-value} and to conjecture that point masses
are its only maximizers. Point masses immediately yield the required
lower bound, whereas the matching upper bound requires control over
all probability distributions on the $2n$ vertices. In
\cite[Proposition~4.5]{CCGP2025}, the statement was proved for $n=3$;
part of the argument relied on a computer-assisted verification of a
two-dimensional inequality on a finite grid. Following
Proposition~4.5, the authors explicitly conjectured that the full
statement remains valid for every
$n\geq3$~\cite[p.~26]{CCGP2025}, but a proof uniform in $n$ remained
unknown.

Equation \eqref{eq:intro-conjectured-value} therefore settles this
conjecture in the full generality in which it was posed. At the same
time, the significance of the result goes beyond resolving this open
problem. The family $K_{n,n}$ provides a natural model in which two
distinct sources of entropy interact: the allocation of mass between
the two parts of the graph and the nonuniformity within each part.
Moreover, it shows that maximizers of the one-step KL contraction
coefficient may fail to have full support. Formula
\eqref{eq:intro-conjectured-value}, together with the characterization
of equality, completely describes this phenomenon for the entire
family $K_{n,n}$.

The proof of the central inequality begins with an extremal theorem of
Gu and Polyanskiy for the Potts
channel~\cite[Proposition~17]{GuPolyanskiy2023}. Their result shows
that, at fixed input relative entropy, the output KL divergence is
maximized by a distribution with one distinguished coordinate. It
therefore yields an exact one-parameter representation of the profile
$\mathcal F_{n,t}$. However, it does not by itself provide an explicit
global upper bound for the profile. After parametrizing the
extremizers, the required affine bound reduces to the nonnegativity of
a two-parameter function $G_{n,t}(a)$.

The key step is a global analysis of the interior critical points of
this function. We parametrize them by a variable $w$ and a critical
curve $t=T(w)$. A generalized Descartes' rule of signs shows that $T$
first strictly decreases and then strictly increases, so that all
possible interior minima lie on a single branch. If $C_n(w)$ denotes
the value of $G_{n,t}$ along this branch, then
\[
  C_n'(w)=T'(w)\log R_n(w).
\]
The strict decrease of $R_n$, together with an analysis of the endpoint
values, yields $C_n(w)>0$ at every finite point of the branch. This
proves the central inequality and completely determines its equality
cases uniformly in $n$, without any computer-assisted verification.

To apply the inequality to $K_{n,n}$, we decompose an arbitrary initial
distribution according to the two parts of the graph. Exact two-block
identities express the relative entropy after one step as the sum of
two contributions. We apply \eqref{eq:intro-entropy-inequality} to the
block carrying the larger mass and a power-type estimate following
from the modified logarithmic Sobolev inequality for the Potts
semigroup to the smaller block
\cite[Proposition~3 and Eq.~(7)]{GuPolyanskiy2023}. Combining these
bounds gives the exact coefficient in
\eqref{eq:intro-conjectured-value}, while the analysis of equality
identifies all maximizers.

The paper is organized as follows. In
Section~\ref{sec:main-results}, we introduce the KL contraction
profile of the Potts channel and state the main results. In
Section~\ref{sec:extremal-reduction}, we derive a one-parameter
representation of the profile and perform the scalar reduction.
Section~\ref{sec:critical-points} contains the global critical-point
analysis of $G_{n,t}$ and the proof of the profile bound. Finally, in
Section~\ref{sec:knn-contraction}, we apply this bound to $K_{n,n}$,
compute the exact KL contraction coefficient, and characterize all
maximizers.

\section{Main results}
\label{sec:main-results}

Let $\mathcal X$ be a finite set, and let $\cP(\mathcal X)$ denote
the simplex of probability measures on $\mathcal X$. For
$\nu,\pi\in\cP(\mathcal X)$ such that $\pi(x)>0$ for every
$x\in\mathcal X$, the relative entropy, or KL divergence, is defined
by
\[
  D(\nu\Vert\pi)
  :=
  \sum_{x\in\mathcal X}
  \nu(x)\log\frac{\nu(x)}{\pi(x)},
\]
with the convention $0\log 0=0$. Throughout the paper, $\log$
denotes the natural logarithm.

Let $P$ be a Markov kernel on $\mathcal X$, and let $\pi$ be a
stationary distribution for $P$, so that $\pi P=\pi$. For
$\nu\in\cP(\mathcal X)$, we write $\nu P$ for the probability measure
defined by $(\nu P)(y)=\sum_{x\in\mathcal X}\nu(x)P(x,y)$ for
$y\in\mathcal X$.

\begin{definition}
The KL contraction coefficient of the pair $(\pi,P)$ is
\[
  \eta_{\KL}(\pi,P)
  :=
  \sup_{\substack{\nu\in\cP(\mathcal X)\\ \nu\ne\pi}}
  \frac{D(\nu P\Vert\pi)}{D(\nu\Vert\pi)}.
\]
\end{definition}

Since $\pi P=\pi$, the nonnegativity of relative entropy and the
data-processing inequality imply that
$0\leq\eta_{\KL}(\pi,P)\leq1$.

We first state a sharp entropy inequality for the Potts channel and
then show that it yields the exact KL contraction coefficient for the
lazy random walk on $K_{n,n}$.

\subsection{A sharp entropy inequality for the Potts channel}
\label{subsec:potts-main-result}

Fix an integer $n\geq3$, write $[n]=\{1,\ldots,n\}$, and let
$U_n=\Unif([n])$. For $t\in[0,1]$, define the Potts channel $Q_t$
on $[n]$ by
\begin{equation}
  Q_t(i,j)
  =
  t\ind_{\{i=j\}}+\frac{1-t}{n},
  \qquad i,j\in[n],
  \label{eq:potts-channel}
\end{equation}
where $\ind_E$ denotes the indicator of $E$. For every
$p\in\cP([n])$,
\begin{equation}
  pQ_t=tp+(1-t)U_n.
  \label{eq:potts-action}
\end{equation}
We also set
\begin{equation}
  d_{\KL}\!\left(t\middle\Vert\frac12\right)
  :=
  t\log(2t)+(1-t)\log\bigl(2(1-t)\bigr),
  \qquad 0\leq t\leq1.
  \label{eq:binary-kl}
\end{equation}
This is the KL divergence between $\Ber(t)$ and $\Ber(1/2)$; the
endpoint values in \eqref{eq:binary-kl} are understood by continuity.

\begin{theorem}[Sharp entropy inequality]
\label{thm:entropy-inequality}
Let $n\geq3$ be an integer, $p\in\cP([n])$, and $t\in[0,1]$. Then
\begin{equation}
  \frac{\log(2n)}{\log n}
  D\bigl(tp+(1-t)U_n\Vert U_n\bigr)
  \leq
  d_{\KL}\!\left(t\middle\Vert\frac12\right)
  +tD(p\Vert U_n).
  \label{eq:central-entropy-inequality}
\end{equation}
Equality holds if and only if $(t,p)=(1/2,U_n)$, or $t=1$ and $p$
is a point mass.
\end{theorem}

For each fixed $n\geq3$, the coefficient $\log(2n)/\log n$ in
\eqref{eq:central-entropy-inequality} is best possible. Indeed, if it
were replaced by a coefficient $C$, then taking $t=1$ and $p$ to be
a point mass would give
$C\log n\leq\log2+\log n=\log(2n)$.

Theorem~\ref{thm:entropy-inequality} may also be interpreted as a
global bound on the nonlinear KL contraction profile of the Potts
channel. For $t\in[0,1]$ and $c\in[0,\log n]$, define
\begin{equation}
  \mathcal F_{n,t}(c)
  :=
  \max\left\{
    D(pQ_t\Vert U_n):
    p\in\cP([n]),\ D(p\Vert U_n)=c
  \right\}.
  \label{eq:potts-profile-definition}
\end{equation}
The maximum in \eqref{eq:potts-profile-definition} exists because the
corresponding level set is a nonempty compact subset of
$\cP([n])$, while the objective function is continuous. Nonemptiness
follows from the continuity of $p\mapsto D(p\Vert U_n)$ along the line
segment joining $U_n$ to any point mass. In
Section~\ref{sec:extremal-reduction}, we derive an exact representation
of this profile through a one-parameter family of extremizers.

\begin{proposition}[Sharp profile bound]
\label{prop:potts-profile-bound}
For every integer $n\geq3$, $t\in[0,1]$, and
$c\in[0,\log n]$,
\begin{equation}
  \mathcal F_{n,t}(c)
  \leq
  \frac{\log n}{\log(2n)}
  \left[
    d_{\KL}\!\left(t\middle\Vert\frac12\right)+tc
  \right].
  \label{eq:potts-profile-bound}
\end{equation}
Equality holds if and only if $(t,c)=(1/2,0)$ or
$(t,c)=(1,\log n)$.
\end{proposition}

\begin{proof}
For every $p\in\cP([n])$ satisfying $D(p\Vert U_n)=c$, the bound
\eqref{eq:potts-profile-bound} follows directly from
Theorem~\ref{thm:entropy-inequality}. Taking the maximum over all such
$p$ proves the inequality.

If equality holds in \eqref{eq:potts-profile-bound}, then any
maximizer in \eqref{eq:potts-profile-definition} must also attain
equality in \eqref{eq:central-entropy-inequality}. By
Theorem~\ref{thm:entropy-inequality}, this is possible only when
$(t,p)=(1/2,U_n)$, or when $t=1$ and $p$ is a point mass. These cases
correspond respectively to $c=0$ and $c=\log n$, and both indeed give
equality.
\end{proof}

We next give an equivalent information-theoretic formulation. For a
probability distribution $r$ on a finite set, write
$H(r):=-\sum_x r(x)\log r(x)$. If a discrete random variable $Z$ has
distribution $r$, we also write $H(Z)=H(r)$.

\begin{proposition}[Conditional-entropy formulation]
\label{prop:conditional-entropy-form}
Let $n\geq3$, $p\in\cP([n])$, and $t\in[0,1]$. Let $(B,X)$ have
joint distribution on $\{0,1\}\times[n]$ given by
$\mathbb P(B=0,X=x)=(1-t)/n$ and
$\mathbb P(B=1,X=x)=tp(x)$ for $x\in[n]$. Then $B\sim\Ber(t)$,
and \eqref{eq:central-entropy-inequality} is equivalent to
\begin{equation}
  H(B\mid X)
  \leq
  \frac{\log2}{\log n}\,H(X).
  \label{eq:conditional-entropy-inequality}
\end{equation}
Equality holds if and only if $(t,p)=(1/2,U_n)$, or $t=1$ and $p$
is a point mass.
\end{proposition}

\begin{proof}
The marginal distribution of $X$ is $q=tp+(1-t)U_n$. Using
$D(r\Vert U_n)=\log n-H(r)$ and the chain rule for entropy, we obtain
\begin{align*}
  H(B\mid X)
  &=H(B)+H(X\mid B)-H(X)\\
  &=\log2
    -d_{\KL}\!\left(t\middle\Vert\frac12\right)
    -tD(p\Vert U_n)
    +D(q\Vert U_n).
\end{align*}
Consequently,
\begin{align*}
  \frac{\log2}{\log n}H(X)-H(B\mid X)
  &=
  d_{\KL}\!\left(t\middle\Vert\frac12\right)
  +tD(p\Vert U_n)
  -\frac{\log(2n)}{\log n}D(q\Vert U_n).
\end{align*}
Thus, \eqref{eq:conditional-entropy-inequality} is equivalent to
\eqref{eq:central-entropy-inequality}, and the identity also preserves
all equality cases.
\end{proof}

\subsection{Application to the complete bipartite graph}
\label{subsec:knn-main-result}

We now turn to the lazy random walk on the complete bipartite graph.
Let $\Omega_n=\{1,2\}\times[n]$, with the two parts of $K_{n,n}$
given by $\{1\}\times[n]$ and $\{2\}\times[n]$. Consider the Markov
kernel
\begin{equation}
  P\bigl((i,x),(j,y)\bigr)
  =
  \begin{cases}
    \dfrac12, & i=j\ \text{and}\ x=y,\\[1mm]
    \dfrac{1}{2n}, & i\ne j,\\[1mm]
    0, & \text{otherwise}.
  \end{cases}
  \label{eq:lazy-knn-kernel}
\end{equation}
Thus, at each step the chain remains at its current vertex with
probability $1/2$ and, with probability $1/2$, moves to a uniformly
chosen vertex in the opposite part. The kernel $P$ is symmetric, and
hence its stationary distribution is $\pi=\Unif(\Omega_n)$.

The following theorem is the main graph-theoretic application of
Theorem~\ref{thm:entropy-inequality}.

\begin{theorem}[Exact KL contraction for the lazy walk on $K_{n,n}$]
\label{thm:knn}
For every integer $n\geq3$ and the kernel
\eqref{eq:lazy-knn-kernel},
\begin{equation}
  \eta_{\KL}(\pi,P)
  =
  \frac{\log n}{2\log(2n)}.
  \label{eq:main-contraction}
\end{equation}
Moreover, for $\nu\in\cP(\Omega_n)$ with $\nu\ne\pi$, equality
\[
  \frac{D(\nu P\Vert\pi)}{D(\nu\Vert\pi)}
  =
  \frac{\log n}{2\log(2n)}
\]
holds if and only if $\nu$ is a point mass on $\Omega_n$.
\end{theorem}

Theorem~\ref{thm:knn} proves the conjecture of Caputo, Chen, Gu, and
Polyanskiy formulated after Proposition~4.5
in~\cite[p.~26]{CCGP2025}. It extends their result for $n=3$ to every
$n\geq3$ and provides a complete characterization of the maximizers.

The case $n=2$, which is not covered by that conjecture, is
exceptional: formula \eqref{eq:main-contraction} remains valid, but
point masses are no longer the only maximizers; see
Proposition~\ref{prop:n-two}.

\section{Extremal reduction for the Potts channel}
\label{sec:extremal-reduction}

In this section, we reduce
\eqref{eq:central-entropy-inequality} to a two-parameter scalar
inequality. Throughout the section, we fix an integer $n\geq3$ and
use the Potts channel $Q_t$ defined in \eqref{eq:potts-channel}.

We shall use the extremal theorem of Gu and Polyanskiy for the Potts
channel~\cite[Proposition~17]{GuPolyanskiy2023}. The following lemma
is the relative-entropy formulation needed here.

\begin{lemma}[Extremal property of the Potts channel]
\label{lem:potts-extremizer}
Let $n\geq3$, $0<t<1$, and $c\in[0,\log n]$. There exists a unique
$a\in[0,1]$ such that $D(p_a\Vert U_n)=c$, where
\begin{equation}
  p_a
  =
  \left(
    \frac{1+(n-1)a}{n},
    \frac{1-a}{n},\ldots,\frac{1-a}{n}
  \right).
  \label{eq:one-heavy}
\end{equation}
Among all $p\in\cP([n])$ satisfying $D(p\Vert U_n)=c$, the quantity
$D(pQ_t\Vert U_n)$ is maximized precisely by the coordinate
permutations of $p_a$.
\end{lemma}

\begin{proof}
In the notation of \cite[Eq.~(12)]{GuPolyanskiy2023}, we have
$Q_t=\mathrm{PC}_t$. Since $0<t<1$, the uniqueness statement in
\cite[Proposition~17]{GuPolyanskiy2023} applies to this channel.

The identity $D(p\Vert U_n)=\log n-H(p)$ shows that fixing
$D(p\Vert U_n)$ is equivalent to fixing $H(p)$, while maximizing
$D(pQ_t\Vert U_n)$ is equivalent to minimizing $H(pQ_t)$. By
\cite[Proposition~17]{GuPolyanskiy2023}, all minimizers are, up to
coordinate permutation, of the form \eqref{eq:one-heavy}. Finally,
the map $a\mapsto D(p_a\Vert U_n)$ is continuous and strictly
increases from $0$ to $\log n$, proving the existence and uniqueness
of $a$.
\end{proof}

Define $\Phi_n(a):=D(p_a\Vert U_n)$ for $0\leq a\leq1$. A direct
calculation gives
\begin{equation}
  \Phi_n(a)
  =
  \frac{1+(n-1)a}{n}\log\bigl(1+(n-1)a\bigr)
  +
  \frac{(n-1)(1-a)}{n}\log(1-a).
  \label{eq:phi-formula}
\end{equation}
In particular, $\Phi_n(0)=0$ and $\Phi_n(1)=\log n$. Moreover,
\eqref{eq:potts-action} yields the identity
\begin{equation}
  p_aQ_t=p_{ta}.
  \label{eq:potts-one-heavy-action}
\end{equation}

Since $\Phi_n$ strictly increases from $0$ to $\log n$, it has an
inverse $\Phi_n^{-1}:[0,\log n]\to[0,1]$. The extremal property in
Lemma~\ref{lem:potts-extremizer} now gives an exact representation of
the profile \eqref{eq:potts-profile-definition}.

\begin{proposition}[Exact representation of the Potts profile]
\label{prop:potts-profile-formula}
For every $t\in[0,1]$ and $c\in[0,\log n]$,
\begin{equation}
  \mathcal F_{n,t}(c)
  =
  \Phi_n\!\left(t\Phi_n^{-1}(c)\right).
  \label{eq:potts-profile-formula}
\end{equation}
If $0<t<1$, then all maximizers in
\eqref{eq:potts-profile-definition} are coordinate permutations of
$p_{\Phi_n^{-1}(c)}$.
\end{proposition}

\begin{proof}
Suppose first that $0<t<1$ and set $a=\Phi_n^{-1}(c)$. By
Lemma~\ref{lem:potts-extremizer}, the maximum in
\eqref{eq:potts-profile-definition} is attained precisely at the
coordinate permutations of $p_a$. In view of
\eqref{eq:potts-one-heavy-action},
$D(p_aQ_t\Vert U_n)=D(p_{ta}\Vert U_n)=\Phi_n(ta)$. This proves
\eqref{eq:potts-profile-formula} and the assertion about the
maximizers.

If $t=0$, then $pQ_0=U_n$ for every $p$, so both sides of
\eqref{eq:potts-profile-formula} vanish. If $t=1$, then $pQ_1=p$,
and hence
$\mathcal F_{n,1}(c)=c=\Phi_n\bigl(\Phi_n^{-1}(c)\bigr)$.
\end{proof}

Formula \eqref{eq:potts-profile-formula} is a direct consequence of
the extremal theorem of Gu and Polyanskiy. The new content of
Theorem~\ref{thm:entropy-inequality} is the sharp global bound
\eqref{eq:potts-profile-bound}, including the optimal constant and
the complete characterization of the equality cases.

Set
$A_n:=\log(2n)/\log n=1+\log2/\log n$ and define
\begin{equation}
  G_{n,t}(a)
  :=
  d_{\KL}\!\left(t\middle\Vert\frac12\right)
  +t\Phi_n(a)-A_n\Phi_n(ta),
  \qquad (t,a)\in[0,1]^2.
  \label{eq:G-definition}
\end{equation}

\begin{proposition}[Scalar reduction]
\label{prop:scalar-reduction}
Let $n\geq3$. Inequality
\eqref{eq:central-entropy-inequality} holds for every
$p\in\cP([n])$ and $t\in[0,1]$ if and only if
\begin{equation}
  G_{n,t}(a)\geq0
  \qquad
  \text{for every }(t,a)\in[0,1]^2.
  \label{eq:scalar-goal}
\end{equation}
Under these equivalent conditions, the characterization of equality
in Theorem~\ref{thm:entropy-inequality} is equivalent to
\begin{equation}
  G_{n,t}(a)=0
  \quad\Longleftrightarrow\quad
  (t,a)=\left(\frac12,0\right)
  \ \text{or}\
  (t,a)=(1,1).
  \label{eq:G-equality-cases}
\end{equation}
\end{proposition}

\begin{proof}
Suppose first that $0<t<1$ and $p\in\cP([n])$. Choose the unique
$a\in[0,1]$ such that $D(p\Vert U_n)=\Phi_n(a)$. By
Lemma~\ref{lem:potts-extremizer},
\begin{equation}
  D\bigl(tp+(1-t)U_n\Vert U_n\bigr)
  \leq
  \Phi_n(ta).
  \label{eq:potts-reduction-bound}
\end{equation}
Therefore, $G_{n,t}(a)\geq0$ implies
\begin{align*}
  A_nD\bigl(tp+(1-t)U_n\Vert U_n\bigr)
  &\leq A_n\Phi_n(ta)\leq
  d_{\KL}\!\left(t\middle\Vert\frac12\right)
  +tD(p\Vert U_n).
\end{align*}
For $t=0$, the central inequality is strict, while for $t=1$ it
reduces to $D(p\Vert U_n)\leq\log n$. Thus,
\eqref{eq:scalar-goal} implies
\eqref{eq:central-entropy-inequality} for every $t\in[0,1]$.

Conversely, for $p=p_a$, identity
\eqref{eq:potts-one-heavy-action} transforms
\eqref{eq:central-entropy-inequality} exactly into
$G_{n,t}(a)\geq0$.

Now let $0<t<1$. The difference between the right- and left-hand
sides of \eqref{eq:central-entropy-inequality} satisfies
\[
  d_{\KL}\!\left(t\middle\Vert\frac12\right)
  +tD(p\Vert U_n)
  -A_nD\bigl(tp+(1-t)U_n\Vert U_n\bigr)
  \geq
  G_{n,t}(a)
  \geq0.
\]
Equality can therefore hold only if $G_{n,t}(a)=0$ and equality also
holds in \eqref{eq:potts-reduction-bound}. By
Lemma~\ref{lem:potts-extremizer}, the latter condition means that
$p$ is a coordinate permutation of $p_a$. If the zeros of $G_{n,t}$
are given by \eqref{eq:G-equality-cases}, then the only interior case
is $(t,a)=(1/2,0)$, which gives $p=U_n$. For $t=0$, the inequality
is strict, while for $t=1$, equality is equivalent to
$D(p\Vert U_n)=\log n$, that is, to $p$ being a point mass. The
converse assertions follow by direct substitution.
\end{proof}

For the subsequent analysis, we compute the derivatives of $\Phi_n$.
For $0<a<1$,
\begin{align}
  \Phi_n'(a)
  &=
  \frac{n-1}{n}
  \log\frac{1+(n-1)a}{1-a},
  \label{eq:phi-first-derivative}\\
  \Phi_n''(a)
  &=
  \frac{n-1}
  {\bigl(1+(n-1)a\bigr)(1-a)}.
  \notag
\end{align}
Thus, $\Phi_n$ is strictly increasing on $[0,1]$ and strictly convex
on $[0,1)$. Moreover,
\begin{align}
  G_{n,0}(a)
  &=\log2,
  \label{eq:G-t-zero}\\
  G_{n,t}(0)
  &=d_{\KL}\!\left(t\middle\Vert\frac12\right),
  \label{eq:G-a-zero}\\
  G_{n,1}(a)
  &=\frac{\log2}{\log n}
    \bigl(\log n-\Phi_n(a)\bigr).
  \label{eq:G-t-one}
\end{align}
It follows that $G_{n,0}(a)>0$, while $G_{n,t}(0)\geq0$, with
equality if and only if $t=1/2$. Since
$0\leq\Phi_n(a)\leq\log n$, we also have $G_{n,1}(a)\geq0$, with
equality if and only if $a=1$.

It remains to consider $0<t<1$. For $0<a<1$,
\[
  \frac{\partial}{\partial a}G_{n,t}(a)
  =
  t\bigl(\Phi_n'(a)-A_n\Phi_n'(ta)\bigr).
\]
As $a\uparrow1$, the first term in parentheses tends to infinity,
whereas $\Phi_n'(ta)\to\Phi_n'(t)<\infty$. Hence
\[
  \lim_{a\uparrow1}
  \frac{\partial}{\partial a}G_{n,t}(a)
  =
  +\infty.
\]
Thus, $a=1$ cannot be a minimizer of
$a\mapsto G_{n,t}(a)$ when $0<t<1$. Consequently, if this function
takes a negative value, then its global minimum is attained at an
interior critical point. The next section is devoted to the
classification of these critical points.

\section{Critical points and unimodality}
\label{sec:critical-points}

Throughout this section, we fix an integer $n\geq3$ and, for
brevity, write
$A:=A_n=\log(2n)/\log n$ and $G_t:=G_{n,t}$. Since
$A=1+\log2/\log n$ and $n\geq3$, we have $1<A<2$.

The functions $q$, $r$, $T$, and $N$ introduced below also depend on
the fixed parameter $n$. To simplify the notation, we suppress this dependence in our
notation.

\subsection{Critical parametrization}

Define the mutually inverse functions
\begin{equation}
  q(a):=\frac{1+(n-1)a}{1-a},
  \qquad
  r(w):=\frac{w-1}{w+n-1}.
  \label{eq:q-r-definition}
\end{equation}
The function $q$ maps $[0,1)$ onto $[1,\infty)$, while $r$ maps
$[1,\infty)$ onto $[0,1)$. It follows from
\eqref{eq:phi-first-derivative} and \eqref{eq:G-definition} that, for
$t>0$ and $0<a<1$,
\begin{equation}
  G_t'(a)
  =
  \frac{t(n-1)}{n}
  \bigl(\log q(a)-A\log q(ta)\bigr).
  \label{eq:G-first-derivative}
\end{equation}

\begin{lemma}[Critical parametrization]
\label{lem:critical-parametrization}
The pairs $(t,a)\in(0,1)^2$ satisfying $G_t'(a)=0$ are in
one-to-one correspondence with the parameters $w\in(1,\infty)$. The
correspondence is given by
\begin{equation}
  a=r(w^A),
  \qquad
  ta=r(w),
  \qquad
  t=T(w):=\frac{r(w)}{r(w^A)}.
  \label{eq:critical-parametrization}
\end{equation}
In particular,
\begin{equation}
  T(w)
  =
  \frac{(w-1)(w^A+n-1)}
  {(w+n-1)(w^A-1)}.
  \label{eq:T-definition}
\end{equation}

Furthermore, let $t\in(0,1]$, $a\in(0,1)$, and
$w=w_t(a):=q(ta)$. Then
\begin{equation}
  \operatorname{sgn}G_t'(a)
  =
  \operatorname{sgn}\bigl(T(w)-t\bigr).
  \label{eq:Gprime-sign}
\end{equation}
\end{lemma}

\begin{proof}
By \eqref{eq:G-first-derivative}, the condition $G_t'(a)=0$ is
equivalent to $q(a)=q(ta)^A$. Set $w:=q(ta)$. Then $w>1$, and
applying the inverse function $r=q^{-1}$ gives
$ta=r(w)$ and $a=r(w^A)$. Hence
$t=r(w)/r(w^A)=T(w)$. Since $A>1$ and $r$ is strictly increasing,
we have $0<r(w)<r(w^A)<1$, so the parameters in
\eqref{eq:critical-parametrization} indeed satisfy $0<t,a<1$.

Conversely, for any $w>1$, set
$a=r(w^A)$ and $t=r(w)/r(w^A)$. Then $ta=r(w)$ and hence
$q(a)=w^A=q(ta)^A$, so $G_t'(a)=0$. The uniqueness of $w$ follows
from $w=q(ta)$. Substitution of the explicit formula for $r$ gives
\eqref{eq:T-definition}.

To prove the sign identity, set again $w=q(ta)$. Then
$ta=r(w)$ and $a=r(w)/t$. Since both $q$ and $r$ are strictly
increasing,
\begin{align*}
  G_t'(a)>0
  &\iff q(a)>w^A\iff a>r(w^A)\iff \frac{r(w)}{t}>r(w^A)\iff T(w)>t.
\end{align*}
The same equivalences hold with $>$ replaced by $=$ or $<$, proving
\eqref{eq:Gprime-sign}.
\end{proof}

\subsection{A generalized Descartes' rule of signs}

We shall use the standard extension of Descartes' rule of signs to
finite sums of monomials with real exponents, with zeros counted
according to multiplicity; see, for example,
\cite[Theorem~3.1]{Jameson2006}. For completeness, we include a
self-contained proof.

For a finite sequence of nonzero real numbers
$(c_0,\ldots,c_m)$, let
$\operatorname{var}(c_0,\ldots,c_m)$ denote the number of sign
changes between consecutive terms.

\begin{lemma}[Generalized Descartes' rule of signs]
\label{lem:generalized-descartes}
Let $F(x)=\sum_{j=0}^{m}c_jx^{\alpha_j}$ for $x>0$, where
$\alpha_0<\alpha_1<\cdots<\alpha_m$, $\alpha_j\in\mathbb R$, and
$c_j\ne0$. Then the number of positive zeros of $F$, counted with
multiplicity, is at most
$\operatorname{var}(c_0,\ldots,c_m)$.
\end{lemma}

\begin{proof}
We argue by induction on $m$. If $m=0$, then $F$ has no positive
zeros, and the assertion is immediate.

Let $m\geq1$. Division by the positive function $x^{\alpha_0}$
changes neither the positive zeros nor their multiplicities. We may
therefore assume without loss of generality that
$\alpha_0=0<\alpha_1<\cdots<\alpha_m$.

Let $Z(F)$ denote the number of positive zeros of $F$, counted with
multiplicity. Since
$F'(x)=\sum_{j=1}^{m}c_j\alpha_jx^{\alpha_j-1}$ and
$\alpha_j>0$ for $j\geq1$, the signs of the coefficients
$c_j\alpha_j$ agree with those of $c_j$. The induction hypothesis
therefore gives
\begin{equation}
  Z(F')
  \leq
  \operatorname{var}(c_1,\ldots,c_m).
  \label{eq:descartes-induction}
\end{equation}
In particular, $F'$ has only finitely many positive zeros. If $F$
had infinitely many distinct positive zeros, then for every $M\geq1$
we could choose $M+1$ of them in increasing order. Rolle's theorem
would then produce at least $M$ distinct positive zeros of $F'$,
which is impossible. Hence $F$ also has only finitely many positive
zeros.

Let $x_1<\cdots<x_k$ be the distinct positive zeros of $F$, with
multiplicities $\mu_1,\ldots,\mu_k$. The derivative $F'$ has a zero
of multiplicity at least $\mu_i-1$ at each $x_i$ and at least one
zero in every interval $(x_i,x_{i+1})$. Thus
$Z(F')\geq\sum_{i=1}^{k}(\mu_i-1)+(k-1)=Z(F)-1$, or equivalently
\begin{equation}
  Z(F)\leq Z(F')+1.
  \label{eq:rolle-multiplicity}
\end{equation}

If $c_0$ and $c_1$ have opposite signs, then
$\operatorname{var}(c_0,\ldots,c_m)
=1+\operatorname{var}(c_1,\ldots,c_m)$, and the result follows
immediately from \eqref{eq:descartes-induction} and
\eqref{eq:rolle-multiplicity}.

Suppose now that $c_0$ and $c_1$ have the same sign. If $F$ has no
positive zeros, there is nothing to prove. Otherwise, let $x_1$ be
its smallest positive zero. Since
$F(x)\to c_0$ and
$F'(x)/(\alpha_1x^{\alpha_1-1})\to c_1$ as $x\downarrow0$, we may
choose $\varepsilon\in(0,x_1)$ such that $F(\varepsilon)$ and
$F'(\varepsilon)$ have the signs of $c_0$ and $c_1$, respectively.
These signs are the same.

By the mean value theorem, there exists
$y\in(\varepsilon,x_1)$ such that
\[
  F'(y)
  =
  \frac{F(x_1)-F(\varepsilon)}{x_1-\varepsilon}
  =
  -\frac{F(\varepsilon)}{x_1-\varepsilon}.
\]
Hence $F'(y)$ has the opposite sign from $F'(\varepsilon)$, and the
intermediate value theorem gives at least one zero of $F'$ in
$(\varepsilon,y)$.

This additional zero lies to the left of the first zero of $F$.
Together with the zeros of $F'$ at the points $x_i$ and between
consecutive zeros of $F$, it gives
$Z(F')\geq1+\sum_{i=1}^{k}(\mu_i-1)+(k-1)=Z(F)$. Since $c_0$ and
$c_1$ have the same sign,
$\operatorname{var}(c_0,\ldots,c_m)
=\operatorname{var}(c_1,\ldots,c_m)$. Therefore,
\[
  Z(F)
  \leq
  Z(F')
  \leq
  \operatorname{var}(c_1,\ldots,c_m)
  =
  \operatorname{var}(c_0,\ldots,c_m),
\]
which completes the induction.
\end{proof}

\subsection{Unimodality of the critical curve}

Define the generalized polynomial
\begin{equation}
\begin{aligned}
  N(w):={}&w^{2A}-Aw^{A+1}
  -(n-2)(A-1)w^A+A(n-1)w^{A-1}-(n-1).
\end{aligned}
\label{eq:N-definition}
\end{equation}

\begin{proposition}[Unimodality of $T$]
\label{prop:T-unimodality}
There exists a unique $w_0>1$ such that $N(w_0)=0$. This zero is
simple, and
\begin{equation}
  T'(w)<0\quad\text{for }1<w<w_0,
  \qquad
  T'(w)>0\quad\text{for }w>w_0.
  \label{eq:T-unimodality}
\end{equation}
In particular, $T$ has a unique global minimum at $w_0$.
\end{proposition}

\begin{proof}
Logarithmic differentiation of $T(w)=r(w)/r(w^A)$ gives
\[
  \frac{T'(w)}{T(w)}
  =
  \frac{n}{(w-1)(w+n-1)}
  -
  \frac{Anw^{A-1}}
  {(w^A-1)(w^A+n-1)}.
\]
Putting the two terms over a common denominator yields
\begin{equation}
  T'(w)
  =
  \frac{nT(w)N(w)}
  {(w-1)(w+n-1)(w^A-1)(w^A+n-1)}.
  \label{eq:Tprime-N}
\end{equation}
All factors in the denominator of \eqref{eq:Tprime-N} are positive
for $w>1$. Hence
$\operatorname{sgn}T'(w)=\operatorname{sgn}N(w)$ for $w>1$.

A direct computation gives
\begin{equation}
  N(1)=N'(1)=0,
  \qquad
  N''(1)=-A(A-1)(n-2)<0.
  \label{eq:N-at-one}
\end{equation}
Thus, $w=1$ is a zero of $N$ of multiplicity exactly two, and
$N(w)<0$ for all $w>1$ sufficiently close to $1$. Moreover,
\begin{equation}
  \lim_{w\to\infty}\frac{N(w)}{w^{2A}}=1,
  \label{eq:N-infinity}
\end{equation}
because $2A>A+1$. In particular, $N(w)>0$ for all sufficiently
large $w$.

It remains to bound the number of positive zeros of $N$. Since
$1<A<2$, the exponents in \eqref{eq:N-definition}, written in
increasing order, are
$0<A-1<A<A+1<2A$. The corresponding coefficients are
\[
  -(n-1),\quad
  A(n-1),\quad
  -(n-2)(A-1),\quad
  -A,\quad
  1.
\]
They are all nonzero, and their sign pattern
$-,+,-,-,+$ has exactly three variations. By
Lemma~\ref{lem:generalized-descartes}, the function $N$ has at most
three positive zeros, counted with multiplicity.

The zero at $w=1$ already has multiplicity two. On the other hand,
\eqref{eq:N-at-one}, \eqref{eq:N-infinity}, and continuity imply the
existence of at least one zero $w_0>1$. This zero is therefore unique
and simple. Consequently, $N(w)<0$ for $1<w<w_0$ and $N(w)>0$ for
$w>w_0$. Together with \eqref{eq:Tprime-N}, this proves
\eqref{eq:T-unimodality}. Thus, $T$ strictly decreases up to $w_0$
and strictly increases thereafter, so $w_0$ is its unique global
minimizer.
\end{proof}

Set $t_0:=T(w_0)$. The explicit formula
\eqref{eq:T-definition} gives
\begin{equation}
  \lim_{w\downarrow1}T(w)=\frac1A,
  \qquad
  \lim_{w\to\infty}T(w)=1.
  \label{eq:T-boundary-limits}
\end{equation}
Since $T(w)>0$ for $w>1$ and $T$ strictly decreases on
$(1,w_0)$, we have $0<t_0<1/A<1$.

\begin{proposition}[Classification of critical points]
\label{prop:critical-point-classification}
For fixed $t\in[0,1]$, the function $a\mapsto G_t(a)$ has the
following structure.

\begin{enumerate}
  \item If $0<t<t_0$, then $G_t$ is strictly increasing on
  $[0,1]$.

  \item If $t=t_0$, then $G_t$ is also strictly increasing on
  $[0,1]$. Its derivative has a unique interior zero at which it does
  not change sign.

  \item If $t_0<t<1/A$, then there are exactly two interior critical
  points $a_-(t)<a_+(t)$. The point $a_-(t)$ is a strict local
  maximum, whereas $a_+(t)$ is a strict local minimum.

  \item If $1/A\leq t<1$, then there is exactly one interior critical
  point $a_+(t)$, and it is a strict local minimum.

  \item For $t=0$, we have $G_0(a)\equiv\log2$, while for $t=1$ the
  function $G_1$ is strictly decreasing on $[0,1]$.
\end{enumerate}

In items 3 and 4, the local minimum is parametrized by the unique
solution $w_+(t)>w_0$ of $T(w)=t$ on the increasing branch of $T$:
\begin{equation}
  a_+(t)=r\bigl(w_+(t)^A\bigr).
  \label{eq:minimizing-branch}
\end{equation}
\end{proposition}

\begin{proof}
Suppose first that $0<t<1$. By
Proposition~\ref{prop:T-unimodality} and
\eqref{eq:T-boundary-limits}, the horizontal line at height $t$ does
not intersect the graph of $T$ when $0<t<t_0$, is tangent to it only
at $w_0$ when $t=t_0$, intersects both monotone branches when
$t_0<t<1/A$, and intersects only the increasing branch when
$1/A\leq t<1$.

By Lemma~\ref{lem:critical-parametrization}, these intersections are
in one-to-one correspondence with all interior critical points of
$G_t$. Moreover, for fixed $t>0$, the map
$a\mapsto w_t(a)=q(ta)$ is strictly increasing. Hence the order of
the critical points in $a$ agrees with the order of the corresponding
intersections in $w$.

If $0<t<t_0$, then $T(w)>t$ for every $w>1$. Therefore,
\eqref{eq:Gprime-sign} gives $G_t'(a)>0$ for all $a\in(0,1)$, and
$G_t$ is strictly increasing.

For $t=t_0$, we have $T(w)\geq t_0$, with equality only at $w=w_0$.
Thus, $G_{t_0}'(a)\geq0$ and has exactly one interior zero. This zero
divides $(0,1)$ into two intervals on each of which
$G_{t_0}'(a)>0$. Hence $G_{t_0}$ is strictly increasing on both
intervals, and continuity at the critical point shows that it is
strictly increasing on all of $[0,1]$.

If $t_0<t<1/A$, the sign of $T(w)-t$ changes across the two
intersections according to $+\to-\to+$. By
\eqref{eq:Gprime-sign}, the first critical point is a strict local
maximum and the second is a strict local minimum.

If $1/A\leq t<1$, there is a single intersection on the increasing
branch of $T$, and the sign changes according to $-\to+$. The
corresponding critical point is therefore a strict local minimum. In
both cases, the minimum corresponds to the unique solution
$w_+(t)>w_0$ of $T(w)=t$, which gives
\eqref{eq:minimizing-branch}.

Finally, the case $t=0$ follows from \eqref{eq:G-t-zero}. For $t=1$,
formula \eqref{eq:G-t-one} and the strict increase of $\Phi_n$ show
that $G_1$ is strictly decreasing on $[0,1]$.
\end{proof}

By Proposition~\ref{prop:critical-point-classification}, every
interior local minimum of $G_t$ for $0<t<1$ lies on a single critical
branch. Define the value of $G_{n,t}$ along this branch by
\[
  C_n(w)
  :=
  G_{n,T(w)}\bigl(r(w^A)\bigr),
  \qquad w\geq w_0.
\]
For $w>w_0$, the point $\bigl(T(w),r(w^A)\bigr)$ corresponds to a
strict local minimum; the endpoint $w=w_0$ is included by continuity.

As observed at the end of Section~\ref{sec:extremal-reduction}, the
endpoint $a=1$ cannot be a minimizer when $0<t<1$. The value at
$a=0$, as well as the cases $t=0$ and $t=1$, is already controlled
by \eqref{eq:G-a-zero}, \eqref{eq:G-t-zero}, and
\eqref{eq:G-t-one}. Therefore, to complete the proof of
\eqref{eq:scalar-goal}, it remains to establish that $C_n(w)\geq0$
on $[w_0,\infty)$. To determine all equality cases, we shall need
the strict inequality $C_n(w)>0$ at every finite point.

\subsection{Analysis of the minimizing critical branch}

Define the auxiliary function
\begin{equation}
  R_n(w)
  :=
  \frac{(w-1)w^{A/n}}{w^A-w},
  \qquad w>1.
  \label{eq:R-definition}
\end{equation}
Since $A>1$, the function $R_n$ is positive on $(1,\infty)$.

\begin{lemma}[Derivative along the minimizing branch]
\label{lem:envelope-derivative}
For every $w>w_0$,
\begin{equation}
  C_n'(w)=T'(w)\log R_n(w).
  \label{eq:Cprime-envelope}
\end{equation}
At $w=w_0$, this identity holds for the right derivative.
\end{lemma}

\begin{proof}
Set $a(w):=r(w^A)$ and $t(w):=T(w)$. By
Lemma~\ref{lem:critical-parametrization}, we have
$t(w)a(w)=r(w)$ and
\[
  \frac{\partial G_{n,t}}{\partial a}
  \bigg|_{(t,a)=(t(w),a(w))}
  =0.
\]
The chain rule therefore gives
\begin{align}
  C_n'(w)
  &=
  T'(w)
  \frac{\partial G_{n,t}}{\partial t}
  \bigg|_{(t,a)=(t(w),a(w))}
  \notag\\
  &\quad+
  a'(w)
  \frac{\partial G_{n,t}}{\partial a}
  \bigg|_{(t,a)=(t(w),a(w))}
  \notag\\
  &=
  T'(w)
  \frac{\partial G_{n,t}}{\partial t}
  \bigg|_{(t,a)=(t(w),a(w))}.
  \label{eq:envelope-step}
\end{align}

For $0<t<1$, it follows directly from \eqref{eq:G-definition} that
\begin{equation}
  \frac{\partial G_{n,t}}{\partial t}(a)
  =
  \log\frac{t}{1-t}
  +\Phi_n(a)-Aa\Phi_n'(ta).
  \label{eq:G-partial-t}
\end{equation}

For $z\geq1$, formulas \eqref{eq:phi-formula} and
\eqref{eq:q-r-definition} give
\begin{equation}
  \Phi_n(r(z))
  =
  \log\frac{n}{z+n-1}
  +\frac{z}{z+n-1}\log z.
  \label{eq:phi-r-identity}
\end{equation}
Indeed,
$1+(n-1)r(z)=nz/(z+n-1)$ and
$1-r(z)=n/(z+n-1)$, and substitution into
\eqref{eq:phi-formula} yields \eqref{eq:phi-r-identity}.

Applying \eqref{eq:phi-r-identity} with $z=w^A$ and using
$\Phi_n'(r(w))=(n-1)\log w/n$, we obtain
\begin{equation}
\begin{aligned}
  &\Phi_n(r(w^A))
  -Ar(w^A)\Phi_n'(r(w))
  =
  \log\frac{n}{w^A+n-1}
  +\frac{A}{n}\log w.
\end{aligned}
  \label{eq:critical-partial-simplification}
\end{equation}
On the other hand, \eqref{eq:T-definition} gives
\[
  1-T(w)
  =
  \frac{n(w^A-w)}
  {(w+n-1)(w^A-1)},
\]
and hence
\begin{equation}
  \frac{T(w)}{1-T(w)}
  =
  \frac{(w-1)(w^A+n-1)}
  {n(w^A-w)}.
  \label{eq:T-odds}
\end{equation}
Substituting \eqref{eq:critical-partial-simplification} and
\eqref{eq:T-odds} into \eqref{eq:G-partial-t}, we find that
\[
  \frac{\partial G_{n,t}}{\partial t}
  \bigg|_{(t,a)=(t(w),a(w))}
  =
  \log\frac{(w-1)w^{A/n}}{w^A-w}
  =
  \log R_n(w).
\]
Together with \eqref{eq:envelope-step}, this proves
\eqref{eq:Cprime-envelope} for $w>w_0$.

At $w=w_0$, we have $T'(w_0)=0$ and
\[
  \frac{\partial G_{n,t}}{\partial a}
  \bigg|_{(t,a)=(T(w_0),\,r(w_0^A))}
  =0.
\]
The same chain rule, applied from the right, therefore gives
$C_{n,+}'(w_0)=0=T'(w_0)\log R_n(w_0)$.
\end{proof}

\begin{proposition}[Strict decrease of $R_n$]
\label{prop:R-monotonicity}
The function $R_n$ is strictly decreasing on $(1,\infty)$, and
\begin{equation}
  \lim_{w\downarrow1}R_n(w)=\frac1{A-1}>1,
  \qquad
  \lim_{w\to\infty}R_n(w)=0.
  \label{eq:R-boundary-limits}
\end{equation}
Consequently, there exists a unique $w_\ast>1$ such that
$R_n(w_\ast)=1$.
\end{proposition}

\begin{proof}
Set $\beta:=A-1=\log2/\log n$. Since $n\geq3$, we have
$0<\beta<1$. Make the substitution $w=e^u$, where $u>0$. Using
$A=1+\beta$, we obtain
\[
  \log R_n(e^u)
  =
  \log(e^u-1)
  +\left(\frac{A}{n}-1\right)u
  -\log(e^{\beta u}-1).
\]
Differentiating and using
$e^v/(e^v-1)=\frac12\bigl(\coth(v/2)+1\bigr)$ gives
\begin{equation}
  2\frac{d}{du}\log R_n(e^u)
  =
  \coth\frac{u}{2}
  -\beta\coth\frac{\beta u}{2}
  -\frac{(1+\beta)(n-2)}{n}.
  \label{eq:R-log-derivative}
\end{equation}

We next prove an auxiliary estimate. Let $x>0$. Since the exponential
function is strictly convex and $0<\beta<1$,
$e^{2\beta x}<(1-\beta)+\beta e^{2x}$. Hence
$e^{2\beta x}-1<\beta(e^{2x}-1)$ and therefore
$2\beta/(e^{2\beta x}-1)>2/(e^{2x}-1)$. Using
$\coth x-1=2/(e^{2x}-1)$, we obtain
\begin{equation}
  \coth x-\beta\coth(\beta x)<1-\beta.
  \label{eq:coth-inequality}
\end{equation}

Applying \eqref{eq:coth-inequality} with $x=u/2$ in
\eqref{eq:R-log-derivative}, we get
\begin{align}
  2\frac{d}{du}\log R_n(e^u)
  &<
  1-\beta-\frac{(1+\beta)(n-2)}{n}
  \notag\\
  &=
  \frac{2\bigl(1-(n-1)\beta\bigr)}{n}.
  \label{eq:R-strict-decay}
\end{align}
Since $2^{n-1}>n$ for every integer $n\geq3$, we have
$\beta>1/(n-1)$. It follows from \eqref{eq:R-strict-decay} that
$\frac{d}{du}\log R_n(e^u)<0$ for every $u>0$. Since $w=e^u$ is
strictly increasing in $u$, the function $R_n$ is strictly decreasing
on $(1,\infty)$.

Finally, \eqref{eq:R-definition} gives
\[
\begin{aligned}
  R_n(w)
  &\sim \frac1{A-1}
  &&\text{as }w\downarrow1,\\
  R_n(w)
  &\sim w^{1+A/n-A}
   =w^{(1-(n-1)\beta)/n}
  &&\text{as }w\to\infty.
\end{aligned}
\]
Since $0<\beta<1$ and $(n-1)\beta>1$, these asymptotics imply both
limits in \eqref{eq:R-boundary-limits}. The existence and uniqueness
of $w_\ast$ follow from the continuity and strict decrease of $R_n$.
\end{proof}

\begin{proposition}[Positivity of $C_n$]
\label{prop:C-positivity}
For every $w\geq w_0$,
\begin{equation}
  C_n(w)>0.
  \label{eq:C-positive}
\end{equation}
Moreover,
\begin{equation}
  \lim_{w\to\infty}C_n(w)=0.
  \label{eq:C-limit}
\end{equation}
\end{proposition}

\begin{proof}
Set $a_0:=r(w_0^A)$. Then $a_0>0$ and, by the definition of $t_0$,
$C_n(w_0)=G_{t_0}(a_0)$. By
Proposition~\ref{prop:critical-point-classification}, the function
$G_{t_0}$ is strictly increasing on $[0,1]$. Therefore,
\[
  C_n(w_0)
  =
  G_{t_0}(a_0)
  >
  G_{t_0}(0)
  =
  d_{\KL}\!\left(t_0\middle\Vert\frac12\right)
  \geq0.
\]
In particular, $C_n(w_0)>0$.

Next, \eqref{eq:T-boundary-limits} and the definition of $r$ imply
that $T(w)\to1$ and $r(w^A)\to1$ as $w\to\infty$. By continuity of
$G_{n,t}(a)$ on $[0,1]^2$,
\[
  \lim_{w\to\infty}C_n(w)
  =
  G_{n,1}(1).
\]
Formula \eqref{eq:G-t-one} and $\Phi_n(1)=\log n$ give
$G_{n,1}(1)=0$, proving \eqref{eq:C-limit}.

For $w>w_0$, Proposition~\ref{prop:T-unimodality} gives
$T'(w)>0$. Lemma~\ref{lem:envelope-derivative} therefore implies
\[
  \operatorname{sgn}C_n'(w)
  =
  \operatorname{sgn}\log R_n(w)
  =
  \operatorname{sgn}\bigl(R_n(w)-1\bigr).
\]
Let $w_\ast$ be the unique point satisfying $R_n(w_\ast)=1$.

The points $w_0$ and $w_\ast$ arise in different ways: $w_0$ is the
unique minimizer of the critical curve $T$, whereas $w_\ast$ is the
unique solution of $R_n(w)=1$. No relation between their order is
assumed, so we consider both possibilities.

If $w_\ast\leq w_0$, then $C_n'(w)<0$ for every $w>w_0$. Thus,
$C_n$ strictly decreases to its limit, which equals zero by
\eqref{eq:C-limit}. Hence $C_n(w)>0$ for every $w\geq w_0$.

If $w_\ast>w_0$, then $C_n$ strictly increases on
$(w_0,w_\ast)$ and strictly decreases on $(w_\ast,\infty)$. On the
first interval, $C_n(w)>C_n(w_0)>0$. On the second, $C_n$ strictly
decreases to zero and therefore remains strictly positive at every
finite point. Thus, \eqref{eq:C-positive} holds in both cases.
\end{proof}

\subsection{Completion of the proof of the entropy inequality}

\begin{proof}[Proof of Theorem~\ref{thm:entropy-inequality}]
By Proposition~\ref{prop:scalar-reduction}, it suffices to prove
\eqref{eq:scalar-goal} and determine all zeros of $G_{n,t}(a)$.

For $t=0$ and $t=1$, nonnegativity and the equality cases already
follow from \eqref{eq:G-t-zero} and \eqref{eq:G-t-one}: we have
$G_{n,0}(a)>0$, while $G_{n,1}(a)\geq0$, with equality only at
$a=1$.

Now let $0<t<1$. If $0<t\leq t_0$, then
Proposition~\ref{prop:critical-point-classification} shows that $G_t$
is strictly increasing on $[0,1]$. Hence
$G_t(a)\geq G_t(0)
=d_{\KL}(t\Vert1/2)\geq0$.

Suppose next that $t_0<t<1$. The function $G_t$ attains its global
minimum on $[0,1]$, and $a=1$ cannot be a minimizer. By
Proposition~\ref{prop:critical-point-classification}, the minimum is
attained either at $a=0$ or at the unique interior minimum
$a_+(t)=r(w_+(t)^A)$, where $w_+(t)>w_0$ and
$T(w_+(t))=t$. In the first case,
$G_t(0)=d_{\KL}(t\Vert1/2)\geq0$. In the second,
$G_t(a_+(t))=C_n(w_+(t))>0$ by
Proposition~\ref{prop:C-positivity}. This proves
\eqref{eq:scalar-goal}.

It remains to determine the zeros of $G_{n,t}$. By
\eqref{eq:G-a-zero}, equality on the boundary $a=0$ is possible only
when $t=1/2$. If $0<t<1$ and $0<a<1$, then any zero would, in view
of the nonnegativity already proved, be a local minimum. By
Proposition~\ref{prop:critical-point-classification}, such a minimum
would lie on the minimizing critical branch, where
Proposition~\ref{prop:C-positivity} gives strict positivity. Hence
there are no interior zeros.

For $0<t<1$, the endpoint $a=1$ cannot be a zero either: otherwise,
by nonnegativity, it would be a one-sided minimizer, contradicting
the conclusion at the end of Section~\ref{sec:extremal-reduction}.
Finally, \eqref{eq:G-t-zero} excludes zeros when $t=0$, while
\eqref{eq:G-t-one} shows that for $t=1$ the unique zero is $a=1$.
Thus, \eqref{eq:G-equality-cases} holds. Proposition
\ref{prop:scalar-reduction} now transfers both the inequality and the
complete characterization of equality to
\eqref{eq:central-entropy-inequality}.
\end{proof}

\section{KL contraction on the complete bipartite graph}
\label{sec:knn-contraction}

In this section, we apply
Theorem~\ref{thm:entropy-inequality} separately to the two parts of
$K_{n,n}$ and prove Theorem~\ref{thm:knn}.

\subsection{Two-block identities}

Let $\Omega_1:=\{1\}\times[n]$ and
$\Omega_2:=\{2\}\times[n]$. Every
$\nu\in\cP(\Omega_n)$ can be written as
\begin{equation}
  \nu(1,x)=t\nu_1(x),
  \qquad
  \nu(2,x)=(1-t)\nu_2(x),
  \qquad x\in[n],
  \label{eq:block-decomposition}
\end{equation}
where $t:=\nu(\Omega_1)$ and
$\nu_1,\nu_2\in\cP([n])$ are the conditional distributions within
the respective parts. If $t=0$ or $t=1$, the conditional
distribution in the part of zero mass may be chosen arbitrarily; all
formulas below are independent of this choice.

\begin{lemma}[Two-block KL identities]
\label{lem:block-identities}
For the decomposition \eqref{eq:block-decomposition},
\begin{equation}
\begin{aligned}
  D(\nu\Vert\pi)
  ={}&d_{\KL}\!\left(t\middle\Vert\frac12\right)
     +tD(\nu_1\Vert U_n)\\
    &+(1-t)D(\nu_2\Vert U_n),
\end{aligned}
  \label{eq:block-input-entropy}
\end{equation}
and
\begin{equation}
\begin{aligned}
  D(\nu P\Vert\pi)
  ={}&\frac12
  D\bigl(t\nu_1+(1-t)U_n\Vert U_n\bigr)\\
  &+\frac12
  D\bigl((1-t)\nu_2+tU_n\Vert U_n\bigr).
\end{aligned}
  \label{eq:block-output-entropy}
\end{equation}
\end{lemma}

\begin{proof}
Under $\nu$, the distribution of the part index is $(t,1-t)$,
whereas under $\pi$ it is $(1/2,1/2)$. The conditional distributions
within the two parts are $\nu_1,\nu_2$ under $\nu$ and $U_n,U_n$
under $\pi$. The chain rule for relative entropy therefore gives
\eqref{eq:block-input-entropy}.

By the definition of the kernel \eqref{eq:lazy-knn-kernel}, for every
$x\in[n]$,
\begin{align*}
  (\nu P)(1,x)
  &=\frac12
    \left(t\nu_1(x)+\frac{1-t}{n}\right),\\
  (\nu P)(2,x)
  &=\frac12
    \left((1-t)\nu_2(x)+\frac{t}{n}\right).
\end{align*}
Thus, $\nu P$ assigns mass $1/2$ to each part, and its conditional
distributions within the two parts are respectively
$t\nu_1+(1-t)U_n$ and $(1-t)\nu_2+tU_n$. A second application of
the chain rule proves \eqref{eq:block-output-entropy}.
\end{proof}

Since both $\pi$ and $P$ are invariant under exchanging the two
parts of the graph, this exchange changes neither
$D(\nu\Vert\pi)$ nor $D(\nu P\Vert\pi)$. We may therefore assume
without loss of generality that $1/2\leq t\leq1$.

\subsection{A bound for the smaller block}

For the second block, which carries the smaller mass, we use a
consequence of the modified logarithmic Sobolev inequality for the
Potts semigroup.

\begin{lemma}[Power-type contraction bound for the Potts channel]
\label{lem:potts-linear-contraction}
For every integer $n\geq3$, every $p\in\cP([n])$, and every
$s\in[0,1]$,
\[
  D\bigl(sp+(1-s)U_n\Vert U_n\bigr)
  \leq
  s^{1+1/\log n}D(p\Vert U_n).
\]
\end{lemma}

\begin{proof}
Let $(\mathsf T_u)_{u\geq0}$ be the Potts semigroup in the
normalization of Gu and Polyanskiy
\cite[p.~772]{GuPolyanskiy2023}. Then
$\mathsf T_u=Q_{\exp(-\frac{n}{n-1}u)}$.

For a nonzero nonnegative function \(g\) on \([n]\), write
\[
  \operatorname{Ent}_{U_n}(g)
  :=
  \mathbb E_{U_n}\!\left[
    g\log\frac{g}{\mathbb E_{U_n}g}
  \right].
\]
Suppose first that $p$ has full support, and set $f=np$, so that $f$
is the density of $p$ with respect to $U_n$. The Potts semigroup is
reversible with respect to $U_n$, and hence the density of
$p\mathsf T_u$ with respect to $U_n$ is $\mathsf T_u f$. In
particular,
$\operatorname{Ent}_{U_n}(f)=D(p\Vert U_n)$ and
$\operatorname{Ent}_{U_n}(\mathsf T_u f)
=D(p\mathsf T_u\Vert U_n)$.

By \cite[Proposition~3]{GuPolyanskiy2023}, the modified logarithmic
Sobolev constant of this semigroup satisfies
\[
  \alpha_1
  \geq
  \frac{n}{n-1}
  \left(1+\frac1{\log n}\right).
\]
Applying the entropy decay formula
\cite[Eq.~(7)]{GuPolyanskiy2023} to $f$, we obtain
\begin{equation}
  D(p\mathsf T_u\Vert U_n)
  \leq
  e^{-\alpha_1u}D(p\Vert U_n).
  \label{eq:potts-entropy-decay}
\end{equation}

Let $0<s<1$ and choose $u>0$ so that
$s=\exp(-\frac{n}{n-1}u)$. Then
$p\mathsf T_u=sp+(1-s)U_n$, while
\[
  e^{-\alpha_1u}
  =
  s^{(n-1)\alpha_1/n}
  \leq
  s^{1+1/\log n}.
\]
Substitution into \eqref{eq:potts-entropy-decay} proves the desired
bound for distributions with full support.

For arbitrary $p$, apply the bound just proved to
$p_\varepsilon=(1-\varepsilon)p+\varepsilon U_n$ and let
$\varepsilon\downarrow0$. The cases $s=0$ and $s=1$ are immediate.
\end{proof}

\subsection{Proof of the main theorem}

\begin{proof}[Proof of Theorem~\ref{thm:knn}]
Recall that $A_n=\log(2n)/\log n$. We first establish the upper
bound. Let $\nu\in\cP(\Omega_n)$ with $\nu\ne\pi$. After possibly
interchanging the two parts, use the decomposition
\eqref{eq:block-decomposition} with $t\geq1/2$, and set
$s:=1-t\leq1/2$ and
$D_i:=D(\nu_i\Vert U_n)$ for $i=1,2$.

Applying Theorem~\ref{thm:entropy-inequality} to the first block gives
\begin{equation}
  A_nD\bigl(t\nu_1+sU_n\Vert U_n\bigr)
  \leq
  d_{\KL}\!\left(t\middle\Vert\frac12\right)+tD_1.
  \label{eq:first-block-bound}
\end{equation}
For the second block, Lemma~\ref{lem:potts-linear-contraction} yields
\begin{equation}
\begin{aligned}
  A_nD\bigl(s\nu_2+tU_n\Vert U_n\bigr)
  &\leq
  A_ns^{1+1/\log n}D_2\\
  &=
  s\bigl(A_ns^{1/\log n}\bigr)D_2.
\end{aligned}
  \label{eq:second-block-prebound}
\end{equation}

Set $\beta:=\log2/\log n$, so that $A_n=1+\beta$. For
$0<s\leq1/2$,
\begin{equation}
  A_ns^{1/\log n}
  \leq
  (1+\beta)e^{-\beta}
  <1,
  \label{eq:second-block-factor}
\end{equation}
where the strict inequality follows from
$\log(1+\beta)<\beta$. When $s=0$, the required bound is immediate.
Thus, \eqref{eq:second-block-prebound} gives, for every
$0\leq s\leq1/2$,
\begin{equation}
  A_nD\bigl(s\nu_2+tU_n\Vert U_n\bigr)
  \leq
  sD_2.
  \label{eq:second-block-bound}
\end{equation}

Adding \eqref{eq:first-block-bound} and
\eqref{eq:second-block-bound} and then using
Lemma~\ref{lem:block-identities}, we obtain
\begin{align*}
  2A_nD(\nu P\Vert\pi)
  &\leq
  d_{\KL}\!\left(t\middle\Vert\frac12\right)
  +tD_1+sD_2=D(\nu\Vert\pi).
\end{align*}
Since $\nu\ne\pi$, it follows that
\begin{equation}
  \frac{D(\nu P\Vert\pi)}{D(\nu\Vert\pi)}
  \leq
  \frac1{2A_n}
  =
  \frac{\log n}{2\log(2n)}.
  \label{eq:knn-upper-bound}
\end{equation}

We now determine the equality cases. If $s>0$ and $D_2>0$, then the
strict inequality in \eqref{eq:second-block-factor} makes
\eqref{eq:second-block-bound} strict. Hence equality in
\eqref{eq:knn-upper-bound} with $s>0$ requires $D_2=0$, that is,
$\nu_2=U_n$. Moreover, since $t<1$, equality in
\eqref{eq:first-block-bound} is possible, by
Theorem~\ref{thm:entropy-inequality}, only when $t=1/2$ and
$\nu_1=U_n$. This gives $\nu=\pi$, which is excluded. Thus, no
admissible measure with $s>0$ attains equality.

If $s=0$, then $t=1$ and $\nu$ is supported on the first part. By
the equality statement in Theorem~\ref{thm:entropy-inequality},
equality holds if and only if $\nu_1$ is a point mass. By symmetry
between the two parts, every maximizer must therefore be a point mass
on $\Omega_n$.

Conversely, let $\nu=\delta_v$ for some $v\in\Omega_n$. The measure
$\delta_vP$ assigns mass $1/2$ to $v$ and mass $1/(2n)$ to each
vertex in the opposite part. Hence
$D(\delta_v\Vert\pi)=\log(2n)$ and
$D(\delta_vP\Vert\pi)=\frac12\log n$, so
\[
  \frac{D(\delta_vP\Vert\pi)}
       {D(\delta_v\Vert\pi)}
  =
  \frac{\log n}{2\log(2n)}.
\]
Thus, point masses attain the upper bound
\eqref{eq:knn-upper-bound}. This proves
\eqref{eq:main-contraction} and completes the characterization of
the maximizers.
\end{proof}

\begin{proposition}[The exceptional case $n=2$]
\label{prop:n-two}
For $n=2$, inequality \eqref{eq:central-entropy-inequality} remains
valid. Up to permutation of the two coordinates, its equality cases
are
\[
  \frac12\leq t\leq1,
  \qquad
  p=p_{a(t)},
  \qquad
  p_a=\left(\frac{1+a}{2},\frac{1-a}{2}\right),
  \qquad
  a(t)=\frac{\sqrt{2t-1}}{t}.
\]

For the lazy random walk on $K_{2,2}$,
$\eta_{\KL}(\pi,P)=1/4$. Point masses, however, are not its only
maximizers. Up to exchanging the two parts of the graph and
permuting coordinates, all maximizers $\nu\ne\pi$ admit a
decomposition \eqref{eq:block-decomposition} of the form
\[
  \frac12<t\leq1,
  \qquad
  \nu_1=p_{a(t)},
  \qquad
  \nu_2=U_2.
\]
When $t=1$, the choice of $\nu_2$ does not affect the measure $\nu$,
and the resulting measures are point masses. For $1/2<t<1$, the
maximizers are not point masses.
\end{proposition}

\begin{proof}
For $n=2$, we have $A_2=2$ and
$r(w)=(w-1)/(w+1)$, while the critical parametrization becomes
\[
  T_2(w)=\frac{w^2+1}{(w+1)^2},
  \qquad w>1.
\]
The function $T_2$ strictly increases from $1/2$ to $1$, since
$T_2'(w)=2(w-1)/(w+1)^3>0$. Moreover, direct substitution gives
$G_{2,T_2(w)}(r(w^2))=0$ for every $w>1$.

The sign identity \eqref{eq:Gprime-sign}, whose proof remains valid
for $n=2$, shows that $a\mapsto G_{2,t}(a)$ is strictly increasing
when $0<t\leq1/2$. When $1/2<t<1$, it has a unique interior
critical point, which is its global minimum, and the preceding
identity shows that the value at this point is zero. The boundary
cases follow from \eqref{eq:G-a-zero}, \eqref{eq:G-t-zero}, and
\eqref{eq:G-t-one}. Solving $t=T_2(w)$ and $a=r(w^2)$ gives
$a=\sqrt{2t-1}/t$. This proves the inequality and characterizes all
its equality cases.

To pass to $K_{2,2}$, observe that
\[
  \Phi_2(a)
  =
  \sum_{k=1}^{\infty}
  \frac{a^{2k}}{(2k-1)(2k)},
  \qquad 0\leq a\leq1.
\]
It follows that
$\Phi_2(sa)\leq s^2\Phi_2(a)$ for $0\leq s\leq1$, with equality
for $0<s<1$ only when $a=0$. Since every distribution on $[2]$ is,
up to a coordinate permutation, of the form $p_a$, we obtain
\begin{equation}
  D\bigl(sp+(1-s)U_2\Vert U_2\bigr)
  \leq
  s^2D(p\Vert U_2).
  \label{eq:binary-potts-contraction}
\end{equation}

Now consider the decomposition \eqref{eq:block-decomposition} with
$t\geq1/2$ and $s=1-t$, and set
$D_i:=D(\nu_i\Vert U_2)$ for $i=1,2$. Apply the inequality already
proved for $n=2$ to the first block and
\eqref{eq:binary-potts-contraction} to the second. Then
\begin{align*}
  2D\bigl(t\nu_1+sU_2\Vert U_2\bigr)
  &\leq
  d_{\KL}\!\left(t\middle\Vert\frac12\right)+tD_1,\\
  2D\bigl(s\nu_2+tU_2\Vert U_2\bigr)
  &\leq
  2s^2D_2
  \leq
  sD_2.
\end{align*}
Together with Lemma~\ref{lem:block-identities}, this gives
$4D(\nu P\Vert\pi)\leq D(\nu\Vert\pi)$ and hence
$\eta_{\KL}(\pi,P)\leq1/4$.

If $0<s\leq1/2$, equality in the second-block estimate is possible
only when $D_2=0$, that is, when $\nu_2=U_2$. Equality in the
first-block estimate then holds precisely when
$\nu_1=p_{a(t)}$, with $a(t)=\sqrt{2t-1}/t$. At $t=1/2$, this gives
$\nu=\pi$, so the admissible maximizers with $s>0$ correspond to
$1/2<t<1$.

If $s=0$, then $t=1$, and equality holds precisely when $\nu_1$ is
a point mass; the choice of $\nu_2$ is immaterial. Every measure
described in the proposition indeed attains equality. This proves the
matching lower bound, the formula for the contraction coefficient,
and the asserted characterization of all maximizers.
\end{proof}




\providecommand{\bysame}{\leavevmode\hbox to3em{\hrulefill}\thinspace}
\providecommand{\MR}{\relax\ifhmode\unskip\space\fi MR }
\providecommand{\MRhref}[2]{%
  \href{http://www.ams.org/mathscinet-getitem?mr=#1}{#2}
}
\providecommand{\href}[2]{#2}

\end{document}